\documentclass[11pt]{article}

\usepackage{algorithm} 
\usepackage[noend]{algpseudocode}
\usepackage[margin=1in]{geometry}
\usepackage{setspace}
\usepackage{lineno}
\usepackage{comment}
\usepackage{soul}

\algrenewcommand\algorithmicrequire{\textbf{Input:}}
\algrenewcommand\algorithmicensure{\textbf{Output:}}

\usepackage[T1]{fontenc}
\usepackage[utf8]{inputenc}
\usepackage{lmodern}
\usepackage{microtype}

\usepackage{amsmath,amssymb,amsthm,mathtools}
\usepackage{bm}

\usepackage[backend=biber,style=numeric,maxbibnames=100,maxalphanames=4,sortcites=true]{biblatex}

\bibliography{general,stacks,queues,track}

\usepackage[dvipsnames,svgnames,x11names,table]{xcolor}
\usepackage[colorlinks]{hyperref}
\usepackage{nicefrac}
\usepackage{graphicx}
\usepackage{algorithm}
\usepackage{authblk}
\usepackage{esvect}
\usepackage[normalem]{ulem}
\usepackage{pgfplots}
\usepackage{multicol}
\usepackage[capitalize,nameinlink,noabbrev]{cleveref}
\usepackage{subcaption}
\usepackage[font=small]{caption}
\usepackage[toc,page]{appendix}
\usepackage{makecell}
\usepackage{array}
\usepackage[inline]{enumitem}
\usepackage{booktabs}

\newcolumntype{C}[1]{>{\centering\arraybackslash}p{#1}}

\pgfplotsset{compat=1.6}

\hypersetup{
	breaklinks = true,
	colorlinks = true,
	citecolor = teal,
	urlcolor = purple,
}

\newtheorem{theorem}{Theorem}
\newtheorem{lemma}{Lemma}

\newtheorem{corollary}{Corollary}

\Crefname{theorem}{Theorem}{Theorems}
\Crefname{theorem2}{Theorem}{Theorems}
\Crefname{lemma}{Lemma}{Lemmas}
\Crefname{lemma2}{Lemma}{Lemmas}
\Crefname{figure}{Fig.}{Figs.}
\Crefname{section}{Section}{Sections}
\Crefname{observation}{Observation}{Observations}
\Crefname{property}{Property}{Properties}
\Crefname{lemma}{Lemma}{Lemmas}
\Crefname{claim}{Claim}{Claims}
\Crefname{claimx}{Claim}{Claims}
\Crefname{figure}{Fig.}{Figs.}
\Crefname{subfigure}{Fig.}{Figs.} 
\Crefname{minipage}{Fig.}{Figs.}
\Crefname{enumi}{Property}{Properties}
\Crefname{reductionrule}{Rule}{Rules}
\Crefname{algorithm}{Algorithm}{Algorithms}

\usepackage{xcolor}
\usepackage{soul}
\definecolor{realblue}{rgb}{0,0,1}
\definecolor{defblue}{rgb}{0.274,0.392,0.666}
\definecolor{darkerblue}{rgb}{0.094,0.455,0.804}
\definecolor{darkblue}{rgb}{0.063,0.306,0.545}
\definecolor{linkblue}{rgb}{0.098,0.098,0.4392}
\definecolor{red}{rgb}{0.627,0.117,0.156}
\definecolor{green}{RGB}{51, 153, 102}
\definecolor{orange}{rgb}{0.903,0.739,0.382}
\definecolor{realred}{rgb}{1,0,0}
\definecolor{lipicsblue}{rgb}{0.08235294118,0.3098039216,0.537254902}

\usepackage{xspace} 
\usepackage[textsize=scriptsize]{todonotes}
\DeclareTextFontCommand{\emph}{\color{defblue}\em}
\DeclareTextFontCommand{\bl}{\color{lipicsblue}}
\hypersetup{colorlinks=true,
	linkcolor=lipicsblue,
	anchorcolor=lipicsblue,
	citecolor=lipicsblue,
	filecolor=lipicsblue,
	menucolor=lipicsblue,
	urlcolor=lipicsblue,
	bookmarksopen=true,
	bookmarksopenlevel=2,
	bookmarksnumbered=true,
	plainpages=false,
}

\usepackage{tocloft}
\title{Improved Bounds on the Track Number of Planar and Beyond-Planar Graphs
}

\author[1]{Michael~A.~Bekos}
\author[2]{Giordano~Da~Lozzo}
\author[3]{Petr~Hliněný}
\author[4]{Michael~Kaufmann}

\affil[1]{University of Ioannina, Ioannina, Greece\\\texttt{bekos@uoi.gr}}
\affil[2]{Roma Tre University, Rome, Italy\\\texttt{giordano.dalozzo@uniroma3.it}}
\affil[3]{Masaryk University, Brno, Czech Republic\\\texttt{hlineny@fi.muni.cz}}
\affil[4]{University of T{\"u}bingen, T{\"u}bingen, Germany\\\texttt{michael.kaufmann@uni-tuebingen.de}}

\date{}

\usepackage{amsmath,amssymb,amsthm}
\usepackage{xspace}
\usepackage{amssymb}

\DeclareMathOperator{\tn}{tn}

\begin{document}
\maketitle
\begin{abstract}
In this work, we improve the upper bound on the track number of $2$-trees and planar $3$-trees from $15$ and $25$ to $12$ and $20$, respectively. As a consequence, the best-known upper bound for planar graphs decreases from
$225$ to $180$; similar improvements are obtained for several classes of graphs for which product structure theorems involving planar partial $3$-trees are known. Our main technical contribution is a new auxiliary lemma to obtain track layouts of rooted trees with ordered child classes, which may be of more general interest.
\end{abstract}

\section{Introduction}
\label{sec:introduction}

A \emph{track layout} of a graph $G$ is a partition of its vertices into linearly ordered independent sets, called \emph{tracks}, such that no two independent edges between the same pair of tracks have their endpoints in opposite orders~\cite{DBLP:journals/dmtcs/DujmovicPW04}. The \emph{track number} of $G$ is the minimum number of tracks over all track layouts of $G$, and is denoted by $\tn(G)$. See \Cref{sec:preliminaries} for details.
Track layouts have close connections to linear layouts of graphs and to three-dimensional drawing of graphs. In particular, bounded track number implies bounded queue number and yields three-dimensional grid drawings of linear volume~\cite{DBLP:journals/dmtcs/DujmovicPW04,DBLP:journals/siamcomp/DujmovicMW05}.

Whether planar graphs have bounded track number was a longstanding open question~\cite{DBLP:journals/dmtcs/DujmovicPW04}. An affirmative answer followed from the bounded queue number of planar graphs established by Dujmovi\'c et al.~\cite{DujmovicJoretMicekMorinUeckerdtWood2020}. Pupyrev~\cite{DBLP:journals/jgaa/Pupyrev20} subsequently proved that every planar $3$-tree admits a $25$-track layout and used this result to etablish that every planar graph admits a $225$-track layout. He also exhibited a planar $3$-tree requiring at least $8$ tracks. Note that for the even more restricted class of $2$-trees Di Giacomo, Liotta and Meijer~\cite{DBLP:journals/comgeo/GiacomoLM05} back in 2005 showed an upper bound of $15$ on their track number, which remains the best known bound to date; the corresponding best-known lower bound for $2$-trees is $7$~\cite{DBLP:journals/siamcomp/DujmovicMW05}.

\medskip\noindent\textbf{Our contribution.} In this paper, we improve the upper bounds for $2$-trees and planar $3$-trees from
$15$ and $25$ to $12$ and $20$, respectively (see \cref{sec:planar-k-trees}) and, as a consequence, the upper bound for planar graphs
from $225$ to $180$ (see \cref{sec:planar-graphs}). Our results also yield improved upper bounds on the track number of non-planar graph classes for which  product structure theorems involving planar partial $3$-trees are known. The improvements stem from an auxiliary lemma to obtain track layouts of rooted trees with ordered child classes (see \cref{lem:auxiliary} in \cref{sec:preliminaries}) which is of its own interest. 

\section{Preliminaries}
\label{sec:preliminaries}

In this section, we provide preliminary notions and notation used throughout this paper.

\medskip\noindent\textbf{Track layouts.} Let $\{V_i:\; 1\le i \le t\}$ be a partition of the vertex set of a graph $G$ such that for every edge $(u,v)$ of $G$, if $u \in V_i$ and $v \in V_j$, then $i \neq j$. Suppose that $\prec_i$ is a total order of $V_i$, for $i=1,\ldots,t$. Then, the ordered set $(V_i, \prec_i)$ is called a \emph{track} and the ordered partition $\{(V_i, \prec_i)\}^t_{i=1}$ is called a \emph{t-track assignment} of $G$. An \emph{X-crossing} in a $t$-track assignment consists of two edges $(u,v)$ and $(u',v')$  such that $u$ and $u'$ are on the same track $V_i$, $v$ and $v'$ are on a different track $V_j$ with $u \prec_i u'$ and $v' \prec_j v$. A \emph{$t$-track layout} is a $t$-track assignment with no X-crossings. 
In other words, a track layout of a graph is a partition of its vertices into ordered independent sets such that the edges between each pair of sets form a non-crossing set. 
The \emph{track number} of a graph $G$, denoted by $\tn(G)$, is the minimum $t$ such that $G$ has a $t$-track layout. 

Given a $t$-track layout $\{(V_i, \prec_i)\}^t_{i=1}$ of a graph $G$ and a set $\mathcal{C}$ of cliques in graph $G$, a total order on $\mathcal{C}$ is a \emph{nice order} if it agrees with the vertex order on every track. More precisely, whenever $C$ precedes $C'$ and a track $V_i$ contains a vertex $u$ of $C$ and a vertex $v$ of $C'$, either $u=v$ or $u\prec_i v$. We say that $\mathcal{C}$ is \emph{nicely ordered} if it admits a nice order~\cite{DBLP:journals/dmtcs/DujmovicPW04,DBLP:journals/jgaa/Pupyrev20}.

\medskip\noindent\textbf{Tree partitions.}
A \emph{tree partition} of a graph $G$ consists of a tree $T$ and a
partition $\{B_x:x\in V(T)\}$ of $V(G)$ into sets called \emph{bags}.
Every edge of $G$ either has both endpoints in one bag or joins two
bags $B_x$ and $B_y$ with $(x,y)\in E(T)$. If $T$ is rooted and $p$
is the parent of $x$ in $T$, we call $B_p$ the \emph{parent bag} of $B_x$. Every $k$-tree admits a rooted tree partition in which each bag induces
a connected graph of treewidth at most $k-1$~\cite{DBLP:journals/siamcomp/DujmovicMW05}.
For each non-root bag $B_x$, the vertices of its parent bag with a
neighbor in $B_x$ form a clique of size at most $k$, called the
\emph{parent clique} $C_x$. When $G$ is a planar $3$-tree, each bag induces a connected outerplanar
graph, and each parent clique has at most three vertices.

\medskip\noindent\textbf{An auxiliary lemma.}
The following lemma refines Lemma~5 from~\cite{DBLP:journals/jgaa/Pupyrev20}.

\begin{lemma}\label{lem:auxiliary}
Let $T$ be a rooted tree in which the children of each vertex are
partitioned into at most $c$ classes, each equipped with a linear
order. Then, $T$ admits a $(c+2)$-track layout satisfying the
following properties:
\begin{enumerate}[label=P.\arabic*,ref=P.\arabic*]
    \item\label{p:1} The children of each vertex belonging to the same class
    appear on the same track in their prescribed order.
    \item\label{p:2} The children of each vertex belonging to different classes
    appear on different tracks.
    \item\label{p:3} No vertex shares a track with its grandparent.
\end{enumerate}
\end{lemma}

\begin{proof}
Let $Q=\{0,\ldots,c+1\}$ be a set of $c+2$ colors and let
$M=\binom{c+2}{2}$. \emph{Associate} each unordered pair of distinct
colors of $Q$ with a distinct integer in $\{0,\ldots,M-1\}$ and
orient each pair arbitrarily, e.g., from the smaller to the
larger color.

To each vertex $x$ of $T$, we assign a color $f(x)\in Q$ and
an integer height $h(x)\in\mathbb{Z}$. Let $\langle s,s'\rangle$
be the oriented pair of colors associated with the integer zero.
We assign color $s$ and height zero to the root of $T$ and
assume, for convenience, that it has a fictitious parent of
color $s'$.

Let $x$ be a vertex of $T$ and assume that its color $f(x)$ and height $h(x)$ have already
been determined. We assign to the classes of its children
distinct colors of $Q$ different from those of $x$ and of the 
parent of $x$. Since there are at most $c$ classes and $c+2$ colors,
such an assignment is always possible. 

Let $y$ be a child of $x$ and let $f(y)$ denote
the color assigned to the class of $y$ as above. Let $r$ be the integer associated with the unique
oriented pair of the colors of $x$ and $y$. 
If the pair is $\langle f(x),f(y)\rangle$, we set $h(y)$
to be the unique integer among
$
    h(x)+1,h(x)+2,\ldots,h(x)+M
$
that is congruent to $r$ modulo $M$. Otherwise (that is, the pair is $\langle f(y),f(x)\rangle$), we set $h(y)$
to be the unique integer among
$
    h(x)-1,h(x)-2,\ldots,h(x)-M
$
that is congruent to $r$ modulo $M$.
In other words, in the former case we set $h(y)$ to be the smallest
integer greater than $h(x)$ that is congruent to $r$ modulo $M$, while in the latter case, we set $h(y)$ to be the largest integer smaller
than $h(x)$ that is congruent to $r$ modulo $M$. 

Observe that the color $f(x)$ of $x$ and its height $h(x)$
uniquely determine the color of its parent. Indeed, among all
pairs containing $f(x)$, exactly one is associated with the
integer $h(x)\bmod M$. The other color of this pair is the
color of the parent of $x$. Since $f(y)$ differs from the
color of the parent of $x$, it follows that
$h(x)\not\equiv h(y)\mod M$. Hence, by construction,
\[
    0<|h(x)-h(y)|<M.
\]

We are now ready to construct the desired $(c+2)$-track layout
of $T$. For each color, we form a track consisting of all
vertices of this color, ordered by increasing height. Vertices
of the same height are ordered according to the order of their
parents, with children of the same parent appearing in the
prescribed order of their class. The root of $T$ precedes all
other vertices of the same color and height. This
recursive definition is well founded, as vertices of the
same color and~height have parents of the same color. Thus,
each track is an independent set and Properties~\ref{p:1}--\ref{p:3}
are satisfied.

It remains to show that no two edges form an X-crossing.
Consider two distinct colors $s$ and $s'$ and assume without
loss of generality that $\langle s,s'\rangle$ is the oriented
pair associated with these colors. Let $r$ be the integer
associated with this pair.
By construction, for every edge between tracks $s$ and $s'$,
the height of its child is congruent to $r$ modulo $M$.
We group these edges according to the height of their children.
Consider one such group and let $q$ be the common height of
its children. By construction, the heights of the endpoints
of its edges on tracks $s$ and $s'$ lie in the intervals
$(q-M,q]$ and $[q,q+M)$, respectively. Since any two distinct
values of $q$ differ by at least $M$, the corresponding
intervals are disjoint and appear in the same order on both
tracks. Hence, two edges whose children have different heights
cannot form an X-crossing.

It remains to consider edges whose children have the same
height $q$. We distinguish two types of such edges according
to the color of their parents. Recall that the pair is oriented
from $s$ to $s'$. Hence, by the height assignment rule, a parent
of color $s$ has height smaller than $q$, whereas a parent of
color $s'$ has height greater than $q$. Consequently, on both
tracks, the endpoints of all edges of the former type precede
those of all edges of the latter type. Thus, two edges of
different types cannot form an X-crossing. Finally, two edges
of the same type cannot form an X-crossing either, since their
children appear at the same height and in the order of their
parents.
Consequently, the resulting layout is a $(c+2)$-track layout
of $T$ satisfying Properties~\ref{p:1}--\ref{p:3}.
\end{proof}

\medskip\noindent\textbf{Strong products.} 
The \emph{strong product} of two graphs $X$ and $Y$, denoted by $X \boxtimes Y$, is the graph whose vertex set is the Cartesian product of the vertex sets of $X$ and $Y$, such that there exists an edge in $X \boxtimes Y$ between the vertices $\langle x_i,y_k \rangle, \langle x_j,y_\ell \rangle$ if and only if one of the following occurs: (a)~$x_i = x_j$ and $(y_k,y_\ell)$ is an edge of $Y$, (b)~$y_k = y_\ell$ and $(x_i,x_j)$ is an edge of $X$, or (c)~$(x_i,x_j)$ is an edge of $X$ and $(y_k,y_\ell)$ is an edge of $Y$.

\section{Planar $2$- and $3$-trees}
\label{sec:planar-k-trees}

In this section, we revisit the construction by
Pupyrev~\cite{DBLP:journals/jgaa/Pupyrev20} that yields
$25$-track layouts for planar $3$-trees. His construction
combines $5$-track layouts of the individual bags of a rooted
tree partition using five height classes. We show that
\cref{lem:auxiliary} allows us to replace these five height
classes with a $4$-track layout of the partition tree, thereby
reducing the number of required tracks to $20$.

\begin{theorem}\label{thm:planar-3-tree}
Every planar $3$-tree admits a $20$-track layout.
\end{theorem}

\begin{proof}
Let $H$ be a planar $3$-tree. Fix a vertex $r$ of $H$ and let
$(T,\{B_x:x\in V(T)\})$ be the rooted tree partition of $H$
obtained by breadth-first search from
$r$~\cite{DBLP:journals/siamcomp/DujmovicMW05}. Each bag $B_x$
induces a connected outerplanar subgraph of $H$. Complete
$H[B_x]$ to maximal outerplanar by adding edges (and vertices
if $H[B_x]$ has less than three vertices). For the remainder
of the proof, write $H[B_x]$ for this completion.
By~\cite[proof of Lemma~4(c)]{DBLP:journals/jgaa/Pupyrev20},
$H[B_x]$ admits a so-called \emph{$2$-clique-colorable} track
layout $\mathcal{L}_x$ on $5$ tracks labeled with \emph{local
labels} $0,1,2,3,4$, that is, the triangular faces of $H[B_x]$,
viewed as cliques on their three vertices, form two nicely
ordered classes $S_x^1$ and $S_x^2$.
For each child $y$ of $x$, let $C_y$ be the clique consisting
of the vertices of $H[B_x]$ that have neighbors in $B_y$,
and choose a triangular face $\Delta_y$ of $H[B_x]$ that
contains $C_y$. Assign $y$ to class $i$ if
$\Delta_y\in S_x^i$, where $i\in\{1,2\}$. Within each class,
order the children of $x$ according to the nice order of their
corresponding faces. Children with the same chosen face may be
listed in any order.

By \cref{lem:auxiliary}, $T$ admits a $4$-track layout
$\mathcal{L}_T$ in which the children of each vertex belonging
to the same class appear on the same track in their prescribed
order, those belonging to different classes appear on different
tracks, and no vertex shares a track with its grandparent.
We construct a layout $\mathcal{L}$ of $H$ on the following
$20$ tracks:
\[
    T_{a,i}, \qquad 0\leq a\leq 4,\quad 0\leq i\leq 3.
\]
For each vertex $x$ on track $i$ of $\mathcal{L}_T$, we
assign the vertices of $B_x$ with local label $a$ to track
$T_{a,i}$. On each track $T_{a,i}$, we order the bags according
to the order of their corresponding vertices on track $i$ of
$\mathcal{L}_T$. Within each bag $B_x$, we retain the vertex
order prescribed by $\mathcal{L}_x$.
Clearly, each track is an independent set. It remains to show
that no two edges form an X-crossing.
Suppose, for a contradiction, that two edges form an X-crossing
between tracks $T_{a,i}$ and $T_{b,j}$.

If $i=j$, both edges are intra-bag edges, since track $i$ of
$\mathcal{L}_T$ is an independent set. As the bags appear in
the same order on tracks $T_{a,i}$ and $T_{b,i}$, the two edges
must belong to the same bag $B_x$. This contradicts the fact
that $\mathcal{L}_x$ is a track layout.
Hence, $i\neq j$, and both edges are inter-bag edges. Since
$\mathcal{L}_T$ is a track layout, their corresponding edges
in $T$ must have a common endpoint $x$, as otherwise they would
form an X-crossing in $\mathcal{L}_T$.
Let $y$ and $z$ be their other endpoints in $T$. If $y=z$,
the two endpoints of the edges of $H$ in the parent bag belong
to the same parent clique and have the same local label. Hence,
they coincide, a contradiction.
Otherwise, $y$ and $z$ are distinct neighbors of $x$ on the
same track of $\mathcal{L}_T$. Since no vertex shares a track
with its grandparent, both $y$ and $z$ are children of $x$.
Moreover, they belong to the same class. Assume without loss
of generality that $y$ precedes $z$ on their common track.
By construction, $\Delta_y$ precedes or coincides with
$\Delta_z$ in the nice order of their class. Since
$C_y\subseteq\Delta_y$ and $C_z\subseteq\Delta_z$, the two
endpoints in $B_x$ either coincide or appear in the same order
as their corresponding endpoints in $B_y$ and $B_z$,
respectively, a contradiction.
Consequently, $\mathcal{L}$ is a track layout of $H$ on at most
$4\cdot 5=20$ tracks.
\end{proof}
Using a similar approach, we can improve the upper bound on the
track number of $2$-trees from
$15$~\cite{DBLP:journals/comgeo/GiacomoLM05} to $12$.
Since the proof follows the same lines as the previous one,
we only describe the necessary changes.

\begin{theorem}\label{thm:2-trees}
Every $2$-tree admits a $12$-track layout.
\end{theorem}

\begin{proof}
In the rooted tree partition of a $2$-tree obtained by
breadth-first search, each bag induces a tree.
Pupyrev~\cite[proof of Lemma~4(b)]{DBLP:journals/jgaa/Pupyrev20}
proved that every tree admits a $2$-clique-colorable track
layout on $3$ tracks labeled with local labels $0$, $1$ and
$2$, that is, its edges, viewed as $2$-cliques, form two
nicely ordered classes.
Since each parent clique consists of at most two vertices,
it is contained in an edge of the corresponding tree
(adding a vertex and an edge if the bag consists of a single
vertex). As in the proof of \cref{thm:planar-3-tree}, we use
the two nicely ordered classes of edges to partition and order
the children of each vertex of the partition tree.
Applying \cref{lem:auxiliary} with $c=2$ yields a $4$-track
layout of the partition tree. Combining this layout with the
$3$-track layouts of the individual bags, as in the proof of
\cref{thm:planar-3-tree}, yields a track layout on at most
$4\cdot 3=12$ tracks.
\end{proof}

Following the same line of reasoning, we obtain the following
more general result, which improves the multiplicative factor of
$2c+1$ in~\cite[Lemma~5]{DBLP:journals/jgaa/Pupyrev20}
to $c+2$.

\begin{theorem}
If every $(k-1)$-tree admits a $c$-clique-colorable $t$-track layout, then every $k$-tree admits a $(c+2)t$-track layout.
\end{theorem}
\begin{proof}
Consider a rooted tree partition of a $k$-tree in which each
bag induces a connected partial $(k-1)$-tree. Complete each
such graph to a $(k-1)$-tree, adding vertices if necessary.
By assumption, each completion admits a $c$-clique-colorable
$t$-track layout. Since each parent clique is contained in a
maximal clique of the corresponding completion, we can
partition the children of each vertex of the partition tree
into at most $c$ ordered classes, as in the proof of
\cref{thm:planar-3-tree}.
Applying \cref{lem:auxiliary} yields a $(c+2)$-track layout
of the partition tree. Combining this layout with the
$t$-track layouts of the individual bags, as in the proof
of \cref{thm:planar-3-tree}, yields the claimed bound.
\end{proof}


\section{Consequences for planar graphs and other graph families}
\label{sec:planar-graphs}

The following lemma gives a common bound for the graph families considered
in this section. We write $P^r$ for the $r$-th power of a path $P$ and
$K_\ell$ for the complete graph on $\ell$ vertices.

\begin{lemma}
\label{lem:product-track-bound}
Let $r$ and $\ell$ be positive integers, let $P$ be a path, and let $H$
be a planar partial $3$-tree. If $G$ is isomorphic to a subgraph of
$P^r\boxtimes K_\ell\boxtimes H$, then
\[
  \tn(G)\le 20\cdot(2r+1)\cdot\ell.
\]
\end{lemma}
\begin{proof}
By~\cite[Theorem~1]{DBLP:journals/corr/abs-2608-27096}, the product $P^r\boxtimes K_\ell\boxtimes H$ admits a track layout on at most $(2r+1)\ell\cdot\tn(H)$ tracks. Since $H$ is a subgraph
of a planar $3$-tree, Theorem~\ref{thm:planar-3-tree} gives
$\tn(H)\le 20$ yielding the claimed upper bound.
\end{proof}

We first apply \cref{lem:product-track-bound} to planar graphs improving the previous upper bound of $225$~\cite{DBLP:journals/jgaa/Pupyrev20} on their track number.

\begin{corollary}\label{thm:planar}
The track number of planar graphs is at most $180$.
\end{corollary}
\begin{proof}
By~\cite[Theorem~3]{DujmovicJoretMicekMorinUeckerdtWood2020}, every planar graph $G$ is isomorphic to a subgraph of $P\boxtimes K_3\boxtimes H$, where $P$ is a path and $H$ is a planar partial $3$-tree. Applying Lemma~\ref{lem:product-track-bound} with $r=1$ and $\ell=3$ gives $\tn(G)\le 20\cdot 3\cdot 3=180$.
\end{proof}

The same approach applies to several families of beyond-planar graphs. In each of the products below, $P$ is a path and $H$ is a planar
partial $3$-tree.

\begin{itemize}
\item Every $1$-planar graph and every optimal $2$-planar graph is isomorphic to a subgraph of $P^2\boxtimes K_3\boxtimes H$~\cite{DBLP:journals/combinatorics/BekosLHK24}. Applying Lemma~\ref{lem:product-track-bound} with $\ell=3$ and $r=2$ gives an upper bound of $20\cdot 5\cdot 3=300$ on the track number of both classes, improving the previous bound of $375$~\cite{DBLP:journals/corr/abs-2608-27096}. 

\item Every optimal $3$-planar graph is isomorphic to a subgraph of $P^3\boxtimes K_4\boxtimes H$~\cite{DBLP:journals/combinatorics/BekosLHK24}.
Applying Lemma~\ref{lem:product-track-bound} with $\ell=4$ and $r=3$ gives an upper bound of $20\cdot 7\cdot 4=560$ on the track number of this class, improving the previous bound of $700$~\cite{DBLP:journals/corr/abs-2608-27096}.

\item Every $k$-framed graph and every $k$-map graph is isomorphic to a subgraph of $P^{\lfloor k/2\rfloor}\boxtimes K_{\max\{3,k-2\}}\boxtimes H$~\cite{DBLP:journals/combinatorics/BekosLHK24}.
Applying Lemma~\ref{lem:product-track-bound} with $\ell=\max\{3,k-2\}$ and $r=\lfloor k/2\rfloor$ gives an upper bound of $20\cdot\bigl(2\lfloor k/2\rfloor+1\bigr)\cdot\max\{3,k-2\}$ on the track number of both classes, improving the coefficient of the previous bound from $25$ to $20$~\cite{DBLP:journals/corr/abs-2608-27096}.
\end{itemize}

\section{Conclusion}
\label{sec:conclusion}

We have shown that $2$-trees and planar $3$-trees admit $12$- and $20$-track layouts, respectively (for intermediate results of independent interest, see~\cite{bekos2026improvedboundstracknumber}). When combined with the planar product structure theorem, the upper bound on the track number of planar $3$-trees yields an upper bound of $180$ on the track number of planar graphs. Improved bounds were also derived for other graph families for which corresponding product structure theorems involving planar $3$-trees are known. 

It is worth noting that the bound of \cref{lem:auxiliary}
is tight. Indeed, consider a non-root vertex whose children
are partitioned into $c$ nonempty classes. By
Properties~\ref{p:2} and~\ref{p:3} and the independence of
each track, this vertex, its parent and one child from each
class must lie on $c+2$ distinct tracks. Hence, further
improvements along these lines may require relaxing some of
the constraints imposed on the layout of the partition tree.
In particular, this observation suggests that closing the gap
between the lower bound of $8$~\cite{DBLP:journals/jgaa/Pupyrev20}
and our upper bound of $20$ on the track number of planar
$3$-trees may require a new approach. 

\medskip\noindent\textbf{AI Statement.} The main result of this paper was obtained via a major contribution of Claude (Fable 5.2 with medium effort) and of ChatGPT (Astra 6.3 with medium effort). Starting from the preceding version of this work~\cite{bekos2026improvedboundstracknumber} which was built on ideas developed by the authors over the last couple of years, Claude derived in a single day an improved upper bound and wrote a sketch of the arguments. The authors then worked towards refining and completing the arguments, and rewrote the paper entirely (with little help from AI) with human-readable proofs. The authors take full responsibility for the content of the paper.

\printbibliography

\end{document}